\documentclass[12pt,reqno, a4paper]{amsart}

\usepackage[utf8]{inputenc}
\usepackage[T1]{fontenc}
\usepackage{amsmath,amsthm}
\usepackage{amsfonts,amssymb}
\usepackage{paralist}
\usepackage{xcolor}
\usepackage{xurl}
\usepackage[colorlinks,citecolor=blue,pagebackref=true,pdftex]{hyperref}
\usepackage[centering,margin=2cm]{geometry}

\usepackage{float}
\usepackage{wrapfig}
\usepackage{graphicx}
\usepackage{tikz}
\usepackage{cleveref}

\newtheorem{thm}{Theorem}[section]
\newtheorem{lem}[thm]{Lemma}
\newtheorem{cor}[thm]{Corollary}
\newtheorem{prop}[thm]{Proposition}
\newtheorem{conjecture}[thm]{Conjecture}

\makeatletter
\newtheorem*{rep@theorem}{\rep@title}
\newcommand{\newreptheorem}[2]{%
  \newenvironment{rep#1}[1]{%
    \hypersetup{linkcolor=black}%
    \def\rep@title{#2~\ref{##1}}%
    \begin{rep@theorem}}%
  {\end{rep@theorem}}}
\makeatother

\theoremstyle{definition}
\newtheorem{defn}[thm]{Definition}
\newtheorem{remark}[thm]{Remark}

\newtheorem{question}[thm]{Question}

\newreptheorem{theorem}{Theorem}

\newtheorem{examplex}[thm]{Example}
\newenvironment{example}
  {\pushQED{\qed}\examplex}
  {\popQED\endexamplex}

\numberwithin{equation}{section}

\newcommand{\Def}[1]{\textbf{#1}}
\newcommand\ov[1]{\overline{#1}}

\renewcommand{\emptyset}{\varnothing}
\newcommand{\eps}{\varepsilon}
\newcommand{\Q}{\mathbb{Q}}
\newcommand{\R}{\mathbb{R}}

\newcommand{\Z}{\mathbb{Z}}

\newcommand{\Lbot}{\hat 0}
\newcommand{\Ltop}{\hat 1}
\newcommand{\op}{\mathrm{op}}

\DeclareMathOperator{\Fix}{Fix}

\DeclareMathOperator{\conv}{conv}

\title{Unconditional Lattices}
\date{\today}

\author{Raman Sanyal}
\address[R.~Sanyal]{Institut f\"ur Mathematik,
Goethe-Universit\"at Frankfurt, Frankfurt am Main, Germany}
\email{sanyal@math.uni-frankfurt.de}



\begin{document}

\begin{abstract}
    Kalai made two tantalizing conjectures concerning the numbers of faces and full flags of centrally-symmetric polytopes. Both conjectures were previously established for the special class of unconditional polytopes. Stanley proposed a generalization of Kalai's $3^d$-conjecture to centrally-symmetric Gorenstein$^*$ lattices. In this note we introduce a lattice-theoretic analogue of unconditional polytopes and prove Stanley's conjecture as well as the corresponding full-flag conjecture in this setting. We show that equality in either bound is attained precisely for the face lattices of Hanner polytopes.
\end{abstract}

\maketitle

\section{Introduction}\label{sec:intro}

A convex polytope $P \subset \R^d$ is \Def{centrally-symmetric (cs)} if
$-P = P$. Among the many questions concerning centrally-symmetric polytopes
(see~\cite{novik}), two prominent conjectures are due to
Kalai~\cite{Kalai,SZ}. Denote by $s(P)$ the number of nonempty faces of $P$
and by $\Phi(P)$ the number of full flags of faces, that is,
$F_0 \subset F_1 \subset \cdots \subset F_d = P$, where $F_i$ is a face
of dimension~$i$.

\begin{conjecture}
    Let $P$ be a $d$-dimensional centrally-symmetric polytope. Then
    \begin{align*}
            s(P) \  & \ge \ 3^d \tag{$3^d$-conjecture}\label{eqn:3^d}\\
            \Phi(P) \  & \ge \ d!2^d \tag{full-flag conjecture}\label{eqn:FFC}
    \end{align*}
    Equality in either bound holds if and only if $P$ is linearly equivalent to a Hanner polytope.
\end{conjecture}

The class of \emph{unconditional} polytopes has proved to be a good testing
ground for conjectures about centrally-symmetric polytopes. Let
$s_i : \R^d \to \R^d$ be the reflection in the coordinate hyperplane
$H_i = \{x : x_i = 0\}$. A full-dimensional polytope $P \subset \R^d$ is
\Def{unconditional} if $s_i(P) = P$ for all $i=1,\dots,d$.
Together with Winter~\cite{SW} we proved the $3^d$-conjecture, including
the characterization of equality, for the larger class of \emph{proper
    locally anti-blocking} polytopes (see~\cite{Shiri}). Chambers and
Portnoy~\cite{CP} independently proved the inequality for unconditional
polytopes. Faifman, Vernicos and Walsh~\cite{FVW} obtained the full-flag
inequality for unconditional polytopes from the volume growth of Funk
balls. Chor~\cite{Chor} proved the full-flag conjecture, including the
characterization of equality, for proper locally anti-blocking polytopes.

More recently, Winter~\cite{Winter} established a remarkable inequality
relating the Mahler volume of a centrally-symmetric polytope to its number
of full flags. Together with the recently announced proof of the symmetric
Mahler conjecture by OpenAI~\cite{OpenAI}, this resolves the full-flag
conjecture, including the characterization of equality.

Both inequalities depend only on the face lattice of $P$. It is therefore
natural to ask to what extent their validity depends on convexity.

\newcommand\inv{c}%
Stanley~\cite[Problem~$3'$]{stanley-probjs} proposed a generalization of
the $3^d$-conjecture to Gorenstein$^*$ lattices. We complement his
conjecture with the corresponding statement for full flags.

All lattices $L$ considered in this paper are finite and graded. We write
$\Phi(L)$ for the number of maximal chains of $L$. We call $L$ a
\Def{centrally-symmetric (cs)} lattice if it admits an involutive lattice
automorphism $\inv : L \to L$ fixing only the minimum $\Lbot$ and maximum
$\Ltop$. The face lattice $L(P)$ of a cs $d$-polytope $P$ is a cs lattice
of rank $d+1$. Moreover, $L(P)$ is \emph{Gorenstein$^*$}, a property
we recall in the next section.

\begin{conjecture}\label{conj:algKalai}
    Let $L$ be a centrally-symmetric Gorenstein$^*$ lattice of rank $d+1$. Then
    \begin{align*}
            |L| \  & \ge \ 3^d + 1 \tag{$3^d$-conjecture}\label{eqn:3d-lattice}\\
            \Phi(L) \  & \ge \ d!2^d \tag{full-flag conjecture}\label{eqn:FFC-lattice}
    \end{align*}
\end{conjecture}

In this note we prove both inequalities and characterize equality for a
lattice-theoretic generalization of unconditional polytopes.
For a lattice automorphism $s : L \to L$ we write $\Fix(s) = \{ x \in L : s(x) = x \}$.

\begin{defn} \label{def:unconditional}
    A finite graded lattice $L$ of rank $d+1$ is \Def{unconditional} if there
    are pairwise commuting involutive lattice automorphisms
    $s_1, \dots, s_d : L \to L$ such that for every $I \subseteq [d]$
    \begin{equation}
      L_I \ := \ \bigcap_{i \in I} \Fix(s_i) 
    \end{equation}
    is a graded lattice of rank $d + 1 - |I|$, and
    \begin{equation}\label{eq:product-compatibility}
        \Fix(s_I) = L_I
        \quad \text{ where } \quad
        s_I \ := \ \prod_{i \in I} s_i \, .
    \end{equation}
\end{defn}

\newcommand\id{\mathrm{id}}%
For $I = \emptyset$ we set $L_\emptyset := L$ and $s_\emptyset = \id$. The rank condition gives $L_{[d]} = \{ \Lbot, \Ltop \}$. By the second condition, $\inv = s_1 s_2 \cdots s_d$ therefore fixes only $\Lbot$ and $\Ltop$.
For every $I \subseteq [d]$, the involutions $\{s_i : i \notin I\}$ make $L_I$ unconditional. The second condition is equivalent to the requirement that the stabilizer of every $x \in L$ is generated by those $s_i$ with $s_i(x) = x$.

It is straightforward to verify that the face lattice of an unconditional
polytope is unconditional. In Section~\ref{sec:balanced} we construct
nonpolytopal unconditional lattices from balanced simplicial complexes.

\begin{thm}\label{thm:main}
    Let $L$ be an unconditional lattice of rank $d+1$ such that
    $L_I$ is Eulerian for every $I \subseteq [d]$. Then
    \[
        |L| \ \ge \ 3^d+1
        \qquad \text{and} \qquad
        \Phi(L) \ \ge \ 2^d d! \, .
    \]
    Equality in either bound holds if and only if $L$ is
    isomorphic to the face lattice of a Hanner polytope.
\end{thm}

In particular, Theorem~\ref{thm:main} applies to every unconditional
Gorenstein$^*$ lattice, since in this case all fixed lattices $L_I$
are Eulerian by Proposition~\ref{prop:ambient-gorenstein}.

In fact, we prove both inequalities under more general
hypotheses. The face bound also holds if every $L_I$ is
Cohen--Macaulay or if every $L_I$ is relatively complemented.
For the full-flag bound it suffices that every $L_I$ is
\Def{thin}, that is, every interval of rank two has exactly
two proper elements.

We give two proofs of the $3^d$-conjecture that generalize the
\emph{face-orbit} arguments of~\cite{CP} and the \emph{relative complements}
of~\cite{SW}. For
the full-flag conjecture, we distill the main lattice-theoretic arguments
from~\cite{Chor}. For both equality cases we follow~\cite{SW} and recover
the lattice from its two-dimensional coordinate sections.

\subsection*{Acknowledgements}
The author would like to thank Martin Winter for inspiring conversations.
Research was supported by the DFG priority program \emph{Combinatorial Synergies} (SPP 2458, project
539866395) as well as by the Spanish-German project COMPOTE (541393733).

\subsection*{AI usage}
The author used ChatGPT to search the literature, explore ideas and
assist in checking and simplifying proofs, in particular in
Proposition~\ref{prop:ambient-gorenstein} and
Sections~\ref{sec:equality} and~\ref{sec:balanced}.

\section{Face orbits}\label{Sec:face_orbits}

Let $L$ be an unconditional lattice of rank $d+1$. For $I \subseteq [d]$, we write $G_I$ for the group of automorphisms generated by $\{s_i : i \in I\}$ and $G = G_{[d]}$.
For an element $x \in L$, we define
the \Def{support}
\[
    S(x) \ := \ \{ i \in [d] : s_i(x) \neq x \}
\]
and write $T(x)=[d]\setminus S(x)$.
By~\eqref{eq:product-compatibility}, the stabilizer of $x$ is $G_{T(x)}$.
Thus $S(gx)=S(x)$ for all $g\in G$ and $|Gx|=2^{|S(x)|}$. In particular, we can talk about the support of an orbit. For each $I \subseteq [d]$ let $c_I$ be the number of orbits with support $I$. We get
\[
    |L| \ = \ \sum_{I \subseteq [d]} c_I 2^{|I|} \, .
\]
Notice that $c_\emptyset = 2$.

If we can prove that $c_I \ge 1$ for all $I \neq \emptyset$, then
\[
    |L|  \ \ge \
    2 + \sum_{k=1}^d \binom{d}{k} 2^k \ = \ 1 + 3^d \, .
\]

Under this hypothesis, equality holds precisely when $c_I=1$
for every nonempty $I\subseteq[d]$.

For a lattice $L$, we write $\ov L=L\setminus\{\Lbot,\Ltop\}$ and
denote its M\"obius function by $\mu_L$.

\begin{thm}\label{thm:mobius}
    Let $L$ be an unconditional lattice of rank $d+1$ such that for all
    $I \subseteq [d]$
    \[
        (-1)^{d+1-|I|}\mu_{L_I}(\Lbot,\Ltop) \ \ge  \ 0 \, .
    \]
    Then $c_I > 0$ for all $I \subseteq [d]$.
\end{thm}

\newcommand{\rEuler}{\ov{\chi}}%
Write $\Delta(P)$ for the order complex of a poset $P$, that is, the simplicial
complex of chains of $P$, including the empty chain. By Philip Hall's theorem,
$\mu_L(\Lbot,\Ltop)=\rEuler(\Delta(\ov{L}))=\sum_{C\in\Delta(\ov{L})}(-1)^{|C|-1}$,
where $\rEuler$ denotes the reduced Euler characteristic.

\begin{proof}
    Since $c_\emptyset=2$, we may assume $d\ge 1$. It suffices to find an element $y \in L$ with full support $S(y)=[d]$. Indeed, for $\emptyset \neq I\subseteq[d]$, the lattice $L_{[d]\setminus I}$ is unconditional and satisfies the same hypothesis. An element of full support in this lattice has support $I$ in $L$.

    For $I \subseteq [d]$ we write $\ov{L}_I = L_I \setminus \{\Lbot,\Ltop\}$. Let $X_I = \Delta(\ov{L}_I)$ be the order complex of $\ov{L}_I$.  We write $X_i := X_{\{i\}}$ and set $X := X_{\emptyset} = \Delta(\ov{L})$ and $W = X_1 \cup X_2 \cup \cdots \cup X_d$.

    Since $\rEuler(X_I)=\mu_{L_I}(\Lbot,\Ltop)$ and $X_I=\bigcap_{i\in I}X_i$,
    inclusion-exclusion yields for the relative Euler characteristic
    \[
        (-1)^{d-1}\rEuler(X,W) \ = \
        (-1)^{d-1}(\rEuler(X) - \rEuler(W))
        \ = \ \sum_{I\subseteq[d]}(-1)^{d+1-|I|}
        \mu_{L_I}(\Lbot,\Ltop) \ > \ 0 \, .
    \]
    All summands are nonnegative by hypothesis, and the term for $I=[d]$ equals $1$ since $L_{[d]}=\{\Lbot,\Ltop\}$.

    We group the terms of the nonzero sum
    $\rEuler(X,W)=\sum_{C \in X \setminus W}(-1)^{|C|-1}$ according to
    $\max C$. Choose $y\in\ov L$ minimal among the elements for which
    the sum over chains with maximum $y$ is nonzero. Then
    \begin{equation}\label{eqn:cancel}
        \sum_{\substack{C\in X\setminus W\\ \max C\preceq y}}(-1)^{|C|-1} \neq 0 \, .
    \end{equation}

    Suppose $s_i(y)=y$ for some $i\in[d]$. We show that the terms on the left in~\eqref{eqn:cancel} cancel in pairs. Let $C\in X\setminus W$ with $\max C\preceq y$.

    Since $C \not\in X_i$, there is a largest $x \in C$ with $s_i(x) \neq x$. Set $z := x \vee s_i(x)$ and define $\varphi(C)$ to be the symmetric difference of $C$ and $\{z\}$.
    That is, we remove $z$ if it belongs to $C$ and add it otherwise.
    Since $x$ and $s_i(x)$ are incomparable and $s_i(y)=y$, we have
    $x \prec z \preceq y$. Every $u \in C$ with $x \prec u$ is fixed by
    $s_i$ and hence satisfies $z \preceq u$.
    Thus $\varphi(C)$ is a chain with $\max\varphi(C)\preceq y$.
    By commutativity, every $s_j$ fixing $x$ also fixes $z$. Hence $S(z)\subseteq S(x)$,
    so inserting or removing $z$ leaves the union of the supports unchanged.
    It follows that $\varphi(C)\in X\setminus W$.
    Finally, $s_i(z)=z$ and thus
    $x$ is still the largest element of $\varphi(C)$ moved by $s_i$ and
    $\varphi^2(C)=C$. As each pair of chains differs by
    one element, their contributions cancel. Hence $S(y)=[d]$.
\end{proof}

A graded lattice $L$ with rank function $\rho$ is \Def{Eulerian} if
$\mu_L(x,y)=(-1)^{\rho(y)-\rho(x)}$ for every $x\preceq y$.
It is \Def{Cohen--Macaulay} over a field $K$ if for all $x\prec y$ the
reduced homology of $\Delta((x,y)_L)$ over $K$ is concentrated in degree
$\rho(y)-\rho(x)-2$. It is \Def{Gorenstein$^*$} over $K$ if each such
complex is a homology sphere of that dimension over $K$.

If every $L_I$ is Eulerian, the signed M\"obius numbers in Theorem~\ref{thm:mobius}
are all $1$. If every $L_I$ is Cohen--Macaulay over $K$, then
\[
    (-1)^{d+1-|I|}\mu_{L_I}(\Lbot,\Ltop)
    =\dim_K\widetilde H_{d-1-|I|}\bigl(\Delta(\ov{L}_I);K\bigr)\ge 0.
\]
This proves the face bound in Theorem~\ref{thm:main} in both cases.\par

\begin{remark}
    In general, the fixed lattices of an unconditional
    Eulerian lattice need not be Eulerian. Let $L$ be obtained from two
    copies of the face lattice of the square $[-1,1]^2$ by identifying
    their minima and maxima. Then $L$ is Eulerian as every nontrivial
    interval has the same number of elements of even and odd rank.
    The coordinate reflections acting simultaneously on both copies
    make $L$ unconditional. Each reflection fixes
    a lattice of rank two with four atoms, which is not Eulerian.
\end{remark}

\begin{prop}\label{prop:ambient-gorenstein}
    Let $L$ be an unconditional lattice of rank $d+1$. If $L$ is
    Gorenstein$^*$ over some field, then $L_I$ is Eulerian for every
    $I\subseteq[d]$.
\end{prop}
\begin{proof}
    By the universal coefficient theorem, a lattice which is Gorenstein$^*$
    over some field is also Gorenstein$^*$ over $\Q$.

    Recall that any two maximal chains of an interval of $L$ can be
    connected by changing one element at a time. This is clear in ranks
    at most two. In higher rank the order complex of the open interval
    is connected, and chains through a common interior element are
    connected by induction on the intervals above and below it.
    Every interval of rank two has exactly two proper elements, since
    its open interval is a homology $0$-sphere. Thus an automorphism of
    an interval fixing a maximal chain fixes each adjacent chain and
    hence the entire interval.

    Fix $I\subseteq[d]$ and $x\prec y$ in $L_I$. Set $r=\rho_L(y)-\rho_L(x)$.
    The case $r=1$ is immediate, so assume $r\ge2$. Let $k$ be the number
    of $i\in I$ for which $s_i$ acts nontrivially on $[x,y]_L$. We claim that
    \[
        \rho_{L_I}(y)-\rho_{L_I}(x)=r-k \, .
    \]
    Indeed, the ranks of $[\Lbot,x]$, $[x,y]$ and $[y,\Ltop]$ add up to
    the rank of the lattice. Passing from $L$ to $L_{\{i\}}$ lowers
    exactly one of these ranks by one. In each of the other two intervals
    $s_i$ fixes a maximal chain and thus acts trivially.
    Consequently, when passing from $L_J$ to $L_{J\cup\{i\}}$ for
    $J\subseteq I\setminus\{i\}$, the rank again drops by one in the
    same interval. This proves the claim.

    Set $X=\Delta((x,y)_L)$. For each of these $k$ involutions $s_i$,
    a maximal chain of $[x,y]_{L_{\{i\}}}$ misses exactly one rank in
    $[x,y]_L$. Neither completion is fixed, so $s_i$ interchanges the two.
    It therefore acts by $-1$ on
    $\widetilde H_{r-2}(X;\Q)$. Indeed, orienting each facet by increasing
    rank, adjacent facets have opposite coefficients in a fundamental
    cycle, and these coefficients are nonzero by the connectivity above.
    For $r=2$ this simply says that interchanging two points negates
    their difference.

    Thus $s_I$ acts on top homology by $(-1)^k$. Every chain preserved
    by $s_I$ is fixed pointwise, so by~\eqref{eq:product-compatibility}
    the fixed subcomplex is $\Delta((x,y)_{L_I})$. The reduced Lefschetz
    trace formula gives
    \[
        \mu_{L_I}(x,y)
        =(-1)^{r-2}\operatorname{tr}\bigl(s_I\mid\widetilde H_{r-2}(X;\Q)\bigr)
        =(-1)^{r-2+k}=(-1)^{r-k} \, . \qedhere
    \]
\end{proof}

\begin{example}[A nonpolytopal Gorenstein$^*$ lattice]\label{ex:projective-space}
    Take a triangulation of $\R P^3$ and delete the interior of a tetrahedron.
    We identify the boundary of the resulting simplicial complex $\Delta$
    with the boundary of the standard simplex $\conv\{e_1,e_2,e_3,e_4\}$.

    As in the passage from anti-blocking to unconditional polytopes, we
    ``mirror'' $\Delta$ into all $16$ orthants. More precisely, for each
    $\eps\in\{\pm1\}^4$ we replace the facet $\conv\{\eps_1e_1,\dots,\eps_4e_4\}$
    of the $4$-crosspolytope by a copy $\Delta_\eps$ of $\Delta$, identifying
    its boundary vertex $e_i$ with $\eps_i e_i$ for $i\in[4]$. Denote the
    resulting simplicial complex by $K$ and let $L$ be its face poset with
    a new maximum $\Ltop$.

    Let $s_i$ interchange corresponding vertices of copies whose labels
    differ only in the $i$th sign. These involutions commute. Every face
    containing a new vertex has trivial stabilizer. A face on the original
    vertices is fixed by $s_I$ precisely when it avoids all vertices
    $\pm e_i$ with $i\in I$. Thus~\eqref{eq:product-compatibility}
    holds and, for $\emptyset\ne I\subsetneq[4]$, $L_I$ is the face
    lattice of the $(4-|I|)$-crosspolytope. Since $L_{[4]}=\{\Lbot,\Ltop\}$,
    $L$ is unconditional of rank five.

    Now $K$ triangulates the connected sum of sixteen copies of $\R P^3$.
    In particular, $K$ is a rational homology $3$-sphere and all nonempty
    faces have spherical links. Hence $L$ is Gorenstein$^*$ over $\Q$.
    On the other hand, $H_1(K;\Z)\cong(\Z/2\Z)^{16}$, so $K$ cannot be
    the boundary of a polytope.
\end{example}

\section{Relative complements}\label{sec:complements}
In this section we adapt the complement construction of~\cite[Section~5]{SW}.
A lattice is \Def{relatively complemented} if for all $x \preceq y \preceq z$
there is a $w \in [x,z]$ such that $y \vee w = z$ and $y \wedge w = x$.
By Crapo's complementation theorem~\cite[Exercise~3.92]{StanleyEC},
an interval $[x,y]$ is complemented whenever $\mu_L(x,y)\neq 0$.
In particular, every Eulerian lattice is relatively complemented.

Throughout this section let $L$ be an unconditional lattice of rank $d+1$.
For $i \in [d]$, let $F \in \ov{L}_{[d] \setminus \{i\}}$.
Set $A=[\Lbot,F]$ and $B=[F,\Ltop]^{\op}$. The \Def{diamond product}
$A\diamond B$ is the lattice
\[
    D \ := \ A\diamond B \ = \ \big((\Lbot,F] \times [F,\Ltop)^{\op}\big) \cup \{\Lbot\} \, ,
\]
where $\op$ denotes the \emph{order dual} and $\Lbot$ is a new minimum.
If $L$ is the face lattice of an unconditional polytope $P$,
then $F$ is one of the two faces on which the coordinate $x_i$ attains its
maximum or minimum. In this case $D$ is the face lattice of $F\times F^\diamond$,
where $F^\diamond$ is the face of $P^\circ$ dual to $F$.
We will use the following observation.

\begin{lem}\label{lem:D_unconditional}
    Suppose that every $L_I$ is relatively complemented.
    Then $D$ is an unconditional graded lattice of rank $d$ with relatively
    complemented fixed lattices with respect to the action of $s_j$ with $j\ne i$.
\end{lem}
\begin{proof}
    For $J\subseteq[d]\setminus\{i\}$, the fixed lattice $D_J$ is the
    diamond product of $[\Lbot,F]_{L_J}$ and $[F,\Ltop]_{L_J}^{\op}$.
    The two ranks add up to $d+1-|J|$, so $D_J$ is graded of rank
    $d-|J|$. Condition~\eqref{eq:product-compatibility} holds in each
    coordinate.

    Intervals in $D_J$ with nonzero minimum are products of intervals.
    In $[\Lbot,(a,b)]$, a complement of an interior element $(x,y)$ is
    obtained by taking a complement of $x$ in $[\Lbot,a]$ if $x\ne a$
    and keeping $a$ otherwise, and similarly in the second coordinate.
    Both coordinates are nonzero and at least one coordinatewise meet
    is zero, so the meet in $D_J$ is $\Lbot$.
\end{proof}

\begin{thm}\label{thm:faces}
    If every $L_I$ is relatively complemented, then for $F$, $A$, $B$ and $D$ as above
    \begin{equation}\label{eq:face-recursion}
        |L| \ \ge \ |L_{\{i\}}|+2(|A|-1)(|B|-1)
        \ = \ |L_{\{i\}}|+2(|D|-1) \, .
    \end{equation}
\end{thm}
\begin{proof}
    Note that $cF=s_i(F)$ is a complement of $F$ in $L$.
    Partition $L\setminus\{\Lbot\}$ into the three sets
    \begin{align*}
        S_+&=\{x\in L:x\wedge F \neq \Lbot,\ x\wedge cF=\Lbot\},\\
        S_-&=\{x\in L:x\wedge F = \Lbot,\ x\wedge cF \neq \Lbot\},\\
        S_0&=(L\setminus\{\Lbot\})\setminus(S_+\cup S_-).
    \end{align*}
    For each $(u,v) \in D \setminus \{\Lbot\}$ choose a complement $x$ of
    $F$ in $[u,v]$. Thus $x\wedge F=u$ and $x\vee F=v$.
    If $z=x\wedge cF \succ \Lbot$, then $z \preceq x \preceq v$ and $cz \preceq F \preceq v$.
    But $z\vee cz=\Ltop$, contradicting $v \prec \Ltop$.
    Hence $x\in S_+$. Its meet and join with $F$ recover $(u,v)$, proving
    \[
        |S_+| \ \ge \ |D| - 1 \, .
    \]

    Since $s_i$ interchanges $F$ and $cF$, it interchanges
    $S_+$ and $S_-$. Thus $|S_-|=|S_+|$ and
    $L_{\{i\}}\setminus\{\Lbot\}\subseteq S_0$. It follows that
    \[
        |L| \ = \ 1+|S_0|+2|S_+|
        \ \ge \ |L_{\{i\}}|+2(|D|-1) \, . \qedhere
    \]
\end{proof}
\begin{cor}\label{cor:relative-complements}
    If each $L_I$ is relatively complemented, then $|L|\ge 3^d+1$.
\end{cor}
\begin{proof}
    We proceed by induction on $d$. For $d=0$ we have $|L|=2$.
    For $d>0$, fix $i\in[d]$. Both $L_{\{i\}}$ and, by Lemma~\ref{lem:D_unconditional},
    $D$ are unconditional lattices of rank $d$ with relatively complemented
    fixed lattices. By~\eqref{eq:face-recursion} and induction,
    \[
        |L| \ \ge \ |L_{\{i\}}|+2(|D|-1)
        \ \ge \ 3^{d-1}+1+2\cdot 3^{d-1} \ = \ 3^d+1 \, . \qedhere
    \]
\end{proof}

\begin{cor}
    If $\Delta(\overline{L_I})$ is a closed homology manifold over a field
    for all $I\subsetneq[d]$, then $|L|\ge 3^d+1$.
\end{cor}
\begin{proof}
    By Corollary~\ref{cor:relative-complements}, it suffices to
    show that each $M=L_I$ is relatively complemented. The restriction of $c$
    to $M$ gives a complement for every proper element of $M$.

    Now let $[x,y]$ be a proper interval of $M$ with $x\prec y$.
    Take saturated chains from $\Lbot$ to $x$ and from $y$ to $\Ltop$.
    Omitting $\Lbot$ and $\Ltop$ from their union gives a nonempty chain in
    $\ov{M}$ whose link in $\Delta(\ov{M})$ is $\Delta((x,y)_M)$.
    This link has the homology of a sphere, so $\mu_M(x,y)\ne 0$ and
    $[x,y]$ is complemented.
\end{proof}

\section{Full flags from fixed sublattices}

In this section we prove the full-flag conjecture for unconditional \emph{thin} lattices, that is, every rank-$2$ interval of $L_I$ has two proper elements for every $I \subseteq [d]$. Our construction of the two lifts is adapted from Chor~\cite[Lemma~3.1]{Chor}.

\begin{lem}\label{lem:two-lifts}
    Let $L$ be a thin graded lattice of rank $d+1$ with an order-preserving involution $s$ whose fixed lattice $L^s$ is graded of rank $d$. Each maximal chain of $L^s$ determines two distinct maximal chains of $L$. Chains obtained from different maximal chains of $L^s$ are distinct.
\end{lem}
\begin{proof}
    Let $D = \{ \Lbot =y_0 \prec y_1 \prec \cdots \prec y_d=\Ltop\} \subset L^s$ be a fixed chain. As a chain of $L$ it misses one ambient rank, that is, there is $k$ such that $\rho_{L}(y_i) = \rho_{L^s}(y_i)$ for $i < k$ and $\rho_{L}(y_i) = \rho_{L^s}(y_i)+1$ for $i \ge k$.

    Set $x_j=y_j$ for $j < k$. As $L$ is thin, the open interval $(y_{k-1},y_k)_L$ contains two elements, and we choose $x_k$ as one of them. For $j=k+1,\ldots,d$, take $x_j$ to be the middle element of $[x_{j-1},y_j]$ other than $y_{j-1}$. This gives a full flag $C = \{ \Lbot=x_0 \prec x_1 \prec \cdots \prec x_d \prec x_{d+1}=\Ltop \}$.

    \begin{figure}[H]
        \centering
        \begin{tikzpicture}[
                x=1.38cm,y=1.19cm, line join=round, line cap=round,
                cover/.style={draw=black!68,line width=.65pt},
                fixed/.style={circle,draw=black!85,fill=white,line width=.85pt,
                        inner sep=0pt,minimum size=5.1pt},
                moving/.style={circle,fill=#1,inner sep=0pt,minimum size=5pt},
                every label/.style={inner sep=2.3pt}
            ]
            \definecolor{liftA}{HTML}{105A83}
            \definecolor{liftB}{HTML}{B4481E}
            \tikzset{first/.style={draw=liftA,line width=1.4pt},
                second/.style={draw=liftB,line width=1.4pt}}

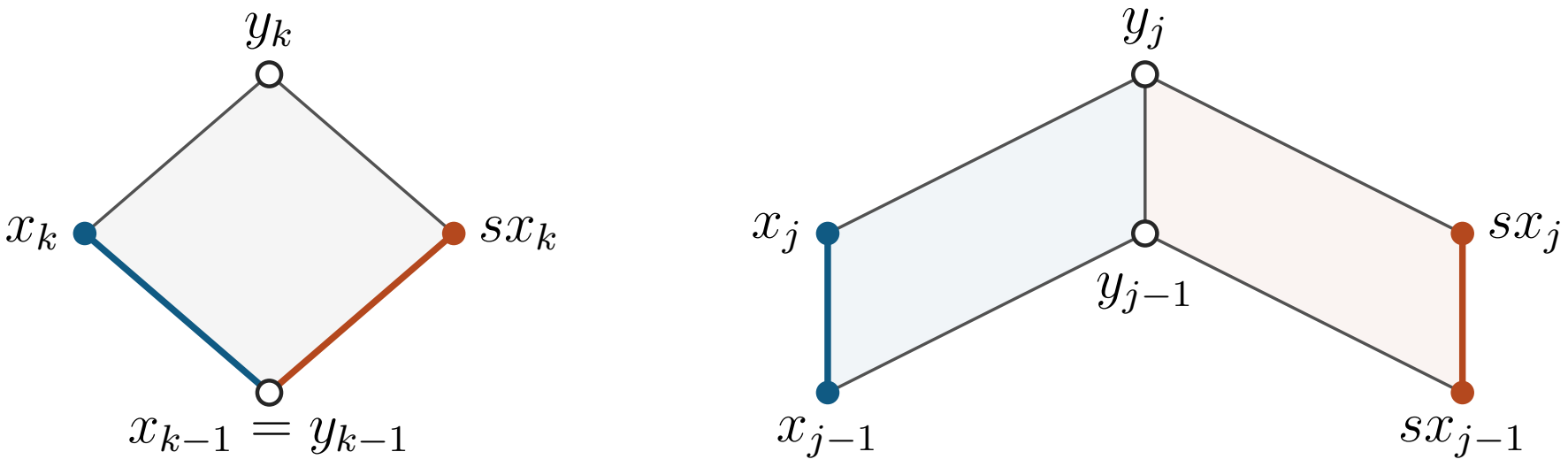
            \coordinate (p) at (0,0);
            \coordinate (a) at (-1,1);
            \coordinate (b) at (1,1);
            \coordinate (q) at (0,2);
            \fill[black!4] (p) -- (a) -- (q) -- (b) -- cycle;
            \draw[cover] (a) -- (q) -- (b);
            \draw[first] (p) -- (a);
            \draw[second] (p) -- (b);
            \node[fixed,label=below:{$x_{k-1}=y_{k-1}$}] at (p) {};
            \node[moving=liftA,label=left:{$x_k$}] at (a) {};
            \node[moving=liftB,label=right:{$sx_k$}] at (b) {};
            \node[fixed,label=above:{$y_k$}] at (q) {};

            \begin{scope}[xshift=6.55cm]
                \coordinate (u) at (-1.72,0);
                \coordinate (v) at (1.72,0);
                \coordinate (x) at (-1.72,1);
                \coordinate (y) at (0,1);
                \coordinate (z) at (1.72,1);
                \coordinate (t) at (0,2);
                \fill[liftA!6] (u) -- (x) -- (t) -- (y) -- cycle;
                \fill[liftB!6] (v) -- (z) -- (t) -- (y) -- cycle;
                \draw[cover] (x) -- (t) -- (z) (u) -- (y) -- (v) (y) -- (t);
                \draw[first] (u) -- (x);
                \draw[second] (v) -- (z);
                \node[moving=liftA,label=below:{$x_{j-1}$}] at (u) {};
                \node[moving=liftB,label=below:{$sx_{j-1}$}] at (v) {};
                \node[moving=liftA,label=left:{$x_j$}] at (x) {};
                \node[moving=liftB,label=right:{$sx_j$}] at (z) {};
                \node[fixed,label=above:{$y_j$}] at (t) {};
                \node[fixed,label={[label distance=3pt]below:{$y_{j-1}$}}] at (y) {};
            \end{scope}
        \end{tikzpicture}
    \end{figure}

    The other chain is $sC$. As $D$ is maximal and $(y_{k-1},y_k)_L$ is preserved by $s$, we obtain $sx_k \neq x_k$. Induction then yields for all $k \le j < d+1$
    \begin{equation}\label{eq:lift-joins}
        sx_j \ \ne \ x_j 
        \qquad \text{ and } \qquad 
        q_s(x_j) \ := \  x_j \vee sx_j \ = \ y_j.
    \end{equation}
    For $j>k$, suppose $sx_j=x_j$. Applying $s$ to $x_{j-1} \prec x_j$ gives $sx_{j-1} \prec x_j$ as well. By induction, $y_{j-1}=x_{j-1}\vee sx_{j-1}\preceq x_j$, contradicting the incomparability of the two middle elements of $[x_{j-1},y_j]$. Thus $x_j$ and $sx_j$ are distinct lower covers of $y_j$, so their join is $y_j$; see the illustration. %

    For $j<k$, $q_s(x_j)=x_j=y_j$. Thus $D$ is recovered from $C$ as $(q_s(x_1),\ldots,q_s(x_d))$. The two choices at rank $k$ give distinct lifts, with first moved rank $k$.
\end{proof}

We next prove that lifts with respect to distinct involutions are disjoint. Our argument differs substantially from Chor's argument, which relies on a characterization of the unique edge through the initial vertex along which a given flag projects to a flag~\cite[Lemmas~2.6 and~3.3]{Chor}.

\begin{lem}\label{lem:disjointness}
    Let $t$ be another involution on $L$ with the same properties as $s$. If $s$ and $t$ commute with $\Fix(st)=\Fix(s)\cap\Fix(t)$, then no full flag is a lift for both $s$ and $t$.
\end{lem}
\begin{proof}
    Suppose the flag $C= \{ \Lbot = x_0 \prec \cdots \prec x_{d+1} = \Ltop \}$ is obtained
    from the $s$-fixed flag $y_0 \prec \cdots \prec y_d$ and from the $t$-fixed flag $z_0 \prec \cdots \prec z_d$. Let $a$ and $b$ be the positions of rank jumps for the two chains and assume that $a \le b$.

    We claim that $y_j = z_j$ for all $j \ge b$. Otherwise let $j$ be maximal with $y_j \neq z_j$. As $y_d = z_d = \Ltop$, we have $j < d$. Then $y_{j+1} = z_{j+1}$ and since $y_{j}$ and $z_{j}$ have the same rank $j+1$ and both are different from $x_{j+1}$, both are the same middle element of $[x_j,y_{j+1}]=[x_j,z_{j+1}]$. Thus $y_j = z_j$.

    Set $v := y_b = z_b$. If $a=b$, then $sx_{b-1} = x_{b-1} = tx_{b-1}$ and both involutions swap the middle elements of $[x_{b-1},v]$. But then $st$ is the identity on $[x_{b-1},v]$, contradicting our assumption $\Fix(st) = \Fix(s) \cap \Fix(t)$.

    If $a<b$, put $u:=y_{b-1}$. Then $u$ is fixed by $s$ and is the middle element of $[x_{b-1},v]$ other than $x_b$. The involution $t$ fixes $x_{b-1}$ and $v$ but moves $x_b$ by~\eqref{eq:lift-joins}. Hence $tx_b=u$. But commutativity gives $sx_b=stu=tsu=tu=x_b$, again a contradiction.
\end{proof}

\begin{thm}\label{thm:flags}
    Let $L$ be an unconditional lattice of rank $d+1 > 1$. If  $L_I$ is thin for all $I \subseteq [d]$, then
    \begin{equation}\label{eq:flag-recursion}
 \Phi(L) \ \ge \ 2\sum_{i=1}^d\Phi(L_{\{i\}}) \ \ge \ 2^d d! \, .
\end{equation}
\end{thm}
\begin{proof}
    For every $i\in[d]$, each maximal chain of $L_{\{i\}}$ gives rise to two distinct maximal chains of $L$ by Lemma~\ref{lem:two-lifts}. By Lemma~\ref{lem:disjointness}, the chains obtained for distinct $i$ are distinct. This gives the first inequality. The second follows by induction together with the fact that $L_{[d]}$ has a single full flag.
\end{proof}

\section{Equality and Hanner lattices}\label{sec:equality}

In this section we characterize the lattices for which equality holds in
Corollary~\ref{cor:relative-complements} or Theorem~\ref{thm:flags}. Note that for polytopes,
the normalized quantities $s(P)/3^d$ and $\Phi(P) / (d!2^d)$ are multiplicative with respect to Cartesian products and invariant with respect to polarity. Moreover, equality holds for every $1$-dimensional polytope. The class of \Def{Hanner polytopes} is the smallest class of polytopes
containing the point and all centrally-symmetric $1$-dimensional polytopes and being closed with respect to polarity and products. Hanner polytopes are unconditional.

\begin{thm}\label{thm:rigidity}
    Let $L$ be an unconditional lattice of rank $d+1$. Either of the following
    hypotheses implies that $L$ is equivariantly isomorphic to the face lattice
    of a Hanner polytope.
    \begin{enumerate}
        \item[\rm (s)] Every $L_I$ is relatively complemented and $|L|=3^d+1$.
        \item[\rm ($\Phi$)] Every $L_I$ is thin and $\Phi(L)=2^d d!$.
    \end{enumerate}
\end{thm}

Both types of $2$-dimensional Hanner polytopes are combinatorially isomorphic to squares but they are not \emph{equivariantly} isomorphic as unconditional polytopes. In~\cite[Section~4]{SW} we used this observation to associate a graph to a proper locally anti-blocking polytope $P$ with $s(P)=3^d$. Every $2$-dimensional coordinate section of $P$ is a quadrilateral and we recorded in the graph which of these quadrilaterals are products (see~\cite[Figures~3 and~4]{SW}). The main step was to recover $P$ from its graph, up to normalization. We will follow the same approach and recover the incidences between the atoms and coatoms of $L$.

\subsection*{The graph of a minimizer}
We call $L$ a \Def{minimizer} if it satisfies (s) or ($\Phi$) of
Theorem~\ref{thm:rigidity}. Throughout let $L$ be a
minimizer of rank $d+1 \ge 2$.
For $J \subseteq [d]$ we define a \Def{coordinate section}
\[
    M_J \ := \ L_{[d]\setminus J} \ = \ \{x\in L : S(x)\subseteq J\} \, .
\]
Thus $M_J$ is an unconditional lattice of rank $|J|+1$ with involutions $s_j$ for $j\in J$.
If $P \subset \R^d$ is an unconditional polytope with face lattice $L$, then $M_J$ is the face lattice of $P \cap \bigcap_{i \notin J} \{ x : x_i = 0 \}$.

As in~\cite[Proposition~11]{SW}, every coordinate section of a minimizer
is again a minimizer.

\begin{prop}
    If $L$ is a minimizer, then so is $M_J$ for every $J \subseteq [d]$.
\end{prop}
\begin{proof}
    It suffices to show this for $L_{\{i\}}$ for every $i\in[d]$. For condition~(s), choose $F$ and $D$ as in
    Section~\ref{sec:complements}. By Lemma~\ref{lem:D_unconditional} we
    can apply Corollary~\ref{cor:relative-complements} to both $L_{\{i\}}$
    and $D$. Together with~\eqref{eq:face-recursion} this gives
    \[
        3^d \ =\ |L|-1
        \ \ge\ (|L_{\{i\}}|-1)+2(|D|-1)
        \ \ge\ 3^{d-1}+2\cdot 3^{d-1} \ =\ 3^d \, .
    \]
    Thus $|L_{\{i\}}|=3^{d-1}+1$ and equality holds in the first inequality
    for every choice of $F$. In case~($\Phi$), we get from~\eqref{eq:flag-recursion}
    \[
        2^d d! \ = \ \Phi(L)
        \ \ge \ 2\sum_{i=1}^d\Phi(L_{\{i\}})
        \ \ge \ 2d\cdot 2^{d-1}(d-1)! \ =\ 2^d d! \, .
    \]
    Hence $\Phi(L_{\{i\}})=2^{d-1}(d-1)!$ for all $i$. Moreover, by the
    proof of Theorem~\ref{thm:flags}, every full flag of $L$ is a lift of a
    full flag of $L_{\{i\}}$ for a unique $i$. We will call such a flag an $i$-lift.
\end{proof}

\begin{prop}
    If $L$ is a minimizer, then $L$ is atomic as well as coatomic.
\end{prop}
\begin{proof}
    By relative complementedness or thinness, every interval of rank $2$
    has at least two proper elements. Thus every element of rank at least
    $2$ is the join of two of its lower covers. By induction every element
    is a join of atoms and, dually, a meet of coatoms.
\end{proof}

The section $M_{\{i\}}$ has precisely two proper elements $F_i^+,F_i^-$,
which are interchanged by $s_i$. We call these the \Def{axis elements}.
Since $M_{\{i\}}$ is a sublattice of $L$, we have
\[
    F_i^+\wedge F_i^- \ = \ \Lbot
    \qquad\text{and}\qquad
    F_i^+\vee F_i^- \ = \ \Ltop \, .
\]

\begin{prop}\label{prop:quadrilateral}
    For every $i \neq j$, $M_{\{i,j\}}$ is the face lattice of a quadrilateral.
\end{prop}
\begin{proof}
    In either case $M_{\{i,j\}}$ has eight proper elements. For~($\Phi$)
    this follows since each of the eight full flags contains two proper
    elements and each proper element belongs to two full flags by thinness.

    The four elements which are not axis elements have support $\{i,j\}$ and form a single orbit. By duality
    we may assume that they are atoms. Thus all coatoms are axis elements.
    Since $M_{\{i,j\}}$ is coatomic, each atom lies below at least two coatoms and hence
    below exactly one member of each pair $F_i^\pm,F_j^\pm$. Applying
    $s_i$ and $s_j$ gives all four choices.
\end{proof}

Following~\cite{SW}, we define a graph $\Gamma=\Gamma(L)$ on $[d]$ by
taking $ij$ to be an edge if the four axis elements are the edges of the
quadrilateral $M_{\{i,j\}}$. Equivalently,
\[
    ij\in E(\Gamma)
    \quad\Longleftrightarrow\quad
    F_i^+\wedge F_j^+\succ\Lbot \, .
\]
Of course, the choice of signs is immaterial. Passing to the dual
interchanges the two types of quadrilaterals and taking a coordinate
section simply restricts the choice of pairs. Thus, as in
\cite[Proposition~12]{SW},
\[
    \Gamma(L^{\op})=\overline{\Gamma(L)}
    \qquad\text{and}\qquad
    \Gamma(M_J)=\Gamma(L)[J] \, .
\]

\subsection*{Reconstructing \texorpdfstring{$L$ from $\Gamma$}{L from \unichar{"0393}}}
In~\cite[Lemma~19]{SW} we recovered the normalized polytope from its
graph $\Gamma$.
To recover the atoms of $L$ we first relate the support of an atom to the
axis elements above it. This is the only step in the reconstruction for
which we distinguish the two cases of Theorem~\ref{thm:rigidity}.

\begin{lem}\label{lem:axis-atom}
    Let $a$ be an atom of $L$. If $s_ja \neq a$, then $a\preceq F_j^\eps$
    for a unique sign $\eps$. Dually, if $b$ is a coatom and $j\in S(b)$,
    then $F_j^\eps\preceq b$ for a unique sign $\eps$.
\end{lem}
\begin{proof}
    Since $F_j^+\wedge F_j^-=\Lbot$, an atom lies below at most one of
    $F_j^+,F_j^-$.

    For~(s), take $F=F_j^+$ in the proof of Theorem~\ref{thm:faces}.
    Recall that $cF=F_j^-$ and that
    \[
        L_{\{j\}}\setminus\{\Lbot\}\ \subseteq\ S_0
        \qquad\text{and}\qquad |S_+|\ \ge\ |D|-1 \, .
    \]
    Since $|L|-1=|S_0|+2|S_+|$ and equality holds in
    \eqref{eq:face-recursion}, we have $S_0=L_{\{j\}}\setminus\{\Lbot\}$.
    In particular, $a\notin S_0$. Thus $a\wedge F_j^\eps\ne\Lbot$ for $\eps = +$ or $\eps = -$.
    As $a$ is an atom, $a\preceq F_j^\eps$.

    For~($\Phi$), we proceed by induction on $d$. For $d=1$ the assertion
    is clear. For $d\ge 2$ we want to find an $i\ne j$ and an atom $y$
    of $L_{\{i\}}$ such that $a\preceq y$ and $s_j y\ne y$. The axis
    elements $F_j^+,F_j^-$ are the same in $L_{\{i\}}$ and $L$, so that
    the assertion will follow by induction.

    Choose a full flag $C = \{ \Lbot \prec x_1 \prec \cdots \prec x_d \prec \Ltop\}$ of $L$ containing both $x_1 = a$ and $a\vee s_j a$. We know that $C$ is the lift of a full flag of $L_{\{i\}}$ for some $i$. Recall from the proof of
    Lemma~\ref{lem:two-lifts} that the flag in $L_{\{i\}}$ from which
    $C$ was lifted starts with the atom
    \[
        y \ =\ x_1\vee s_i x_1 \ =\ a\vee s_i a \, .
    \]
    If $s_i a\ne a$, then the first moved rank is $1$. In this case $y$
    has rank two in $L$ and $s_i$ moves $x_2$ by~\eqref{eq:lift-joins}.
    This explains the choice of $C$:  if $i=j$, then
    $y=a\vee s_j a$ belongs to $C$ and has rank two. Hence $x_2=y$
    is fixed by $s_j$, a contradiction. Thus $i\ne j$.

    It remains to show that $s_j$ moves $y$. This is clear if $y=a$.
    Otherwise $[\Lbot,y]$ is an interval of rank two in $L$ with atoms
    $a$ and $s_i a$. If $s_j$ fixed $y$, it would permute these two
    atoms by thinness. As $s_j a\ne a$, this would give $s_j a=s_i a$.
    But then $s_i s_j$ fixes $a$, contrary to~\eqref{eq:product-compatibility}.
    By induction in $L_{\{i\}}$ we get $a\preceq y\preceq F_j^\eps$.

    Both hypotheses are invariant under order duality, which gives the
    assertion for coatoms.
\end{proof}

The converse of Lemma~\ref{lem:axis-atom} is immediate. If an atom $a$
lies below $F_i^\eps$, then $s_i a\ne a$.
Indeed, otherwise $a\preceq F_i^+\wedge F_i^-=\Lbot$. Together with
Lemma~\ref{lem:axis-atom} this shows that the axis elements above $a$
give precisely one sign for each $i\in S(a)$ and no others. Moreover,
any two of them have nonzero meet. It follows that $S(a)$ is a clique
of $\Gamma$. Dually, the support of a coatom is an independent set of
$\Gamma$. These observations apply to every coordinate section.

The following is the analogue of~\cite[Proposition~17]{SW}. We use the same
argument as in the proof of Proposition~\ref{prop:quadrilateral}.

\begin{prop}\label{prop:clique-meet}
    Let $\emptyset\ne J\subseteq[d]$ and choose signs $\eps_i$ for $i\in J$.
    Then
    \begin{equation}\label{eq:clique-meet}
        \bigwedge_{i\in J}F_i^{\eps_i}\succ\Lbot
        \quad\Longleftrightarrow\quad
        J\text{ is a clique of }\Gamma \, .
    \end{equation}
    In this case the meet is an atom of $M_J$ with support $J$.
\end{prop}
\begin{proof}
    If the meet is nonzero, then so are all pairwise meets and $J$ is a clique. Conversely,
    let $J$ be a clique. The support of every coatom of $M_J$ is an
    independent set of $\Gamma[J]$ and hence a singleton. Thus all
    coatoms of $M_J$ are axis elements.

    Let $a$ be an atom of $M_J$. By coatomicity, the set of coatoms above
    an element decreases strictly at each of the $|J|$ steps of a maximal
    chain from $a$ to $\Ltop$. Hence at least $|J|$ coatoms lie above $a$. Since
    $F_i^+\wedge F_i^-=\Lbot$, there is exactly one for each $i\in J$.
    Thus $S(a)=J$ and $a$ is the meet of these coatoms. Applying the
    $s_i$ gives all choices of signs.
\end{proof}

A \Def{signed subset} of $[d]$ is a set $J\subseteq[d]$ together with a
choice of signs $\eps_i$ for $i\in J$. We identify it with the set of
axis elements $\{F_i^{\eps_i}:i\in J\}$. As in the proof of~\cite[Lemma~19]{SW},
we now pass from the coordinate sections to $L$.

\begin{cor}\label{cor:signed-cliques}
    Taking meets gives a bijection from the signed maximal cliques of
    $\Gamma$ to the atoms of $L$. Dually, taking joins gives a bijection
    from the signed maximal independent sets to the coatoms.
\end{cor}
\begin{proof}
    Let $a$ be an atom of $L$. Then $a$ is also an atom of $M_{S(a)}$.
    By Proposition~\ref{prop:clique-meet} the meet of the axis elements
    above $a$ is an atom of this section and hence equals $a$. If the
    clique $S(a)$ extended to a larger clique $S(a)\cup\{j\}$, then
    $a\wedge F_j^+\succ\Lbot$ by~\eqref{eq:clique-meet}. This would give
    $a\preceq F_j^+$ and hence $j\in S(a)$, a contradiction.

    Conversely, let $A$ be a signed maximal clique. Since $\bigwedge A$
    is nonzero, there is an atom $a$ below it. By maximality, $A$ is
    precisely the set of axis elements above $a$. Hence $\bigwedge A=a$
    by the first part. The assertion for coatoms follows by duality.
\end{proof}

\begin{prop}\label{prop:signed-incidence}
    An atom lies below a coatom if and only if their signed sets intersect.
    In particular, $\Gamma$ determines $L$ up to equivariant isomorphism.
\end{prop}
\begin{proof}
    A common axis element lies above the atom and below the coatom.
    Conversely, suppose that an atom $a$ lies below a coatom $b$. Since
    $a\vee ca=\Ltop$, we have $ca\not\preceq b$. Thus $S(a)$ and $S(b)$
    intersect, for otherwise $s = \prod_{i \in S(a)} s_i$ would fix $b$ and take $a$ to $ca$.
    Since $c$ reverses all signs, opposite signs at a common index would
    give $ca$ and $b$ a common axis element, again a contradiction.

    By atomicity, mapping each element to the set of atoms below it is
    an order embedding. By coatomicity, its image consists of all
    intersections of the sets associated to coatoms. Thus $\Gamma$
    determines $L$ and the action, as $s_i$ simply changes the sign at
    $i$ whenever present.
\end{proof}

\subsection*{Hanner polytopes}
It remains to determine which graphs occur. As in~\cite[Section~4.3]{SW},
the only obstruction is an induced path on four vertices.

\begin{proof}[Proof of Theorem~\ref{thm:rigidity}]
    Let $L$ be a minimizer. The case $d=0$ is clear, so assume
    $d\ge 1$. Suppose that $\Gamma[J]$ is a path $\Pi_3$ on four vertices,
    say $1,2,3,4$ in this order. Its maximal cliques are $12,23,34$ and
    its maximal independent sets are $13,14,24$. Consider the polytope
    \[
        C(\Pi_3) \ =\ \conv\{ \pm e_i\pm e_j : ij=12,23,34\}
    \]
    of~\cite[Section~4.3]{SW}. These twelve points are its vertices
    and its facet-defining inequalities are $\pm x_k\pm x_l\le 1$ for
    $kl=13,14,24$, with all choices of signs~\cite[Appendix~A]{Chor}.
    A vertex satisfies such an inequality with equality precisely when
    the two pairs have a common index and the signs at this index agree.
    Thus the vertex--facet incidences are exactly the atom--coatom
    incidences of $M_J$ by Corollary~\ref{cor:signed-cliques} and
    Proposition~\ref{prop:signed-incidence}.
    It follows that $M_J\cong L(C(\Pi_3))$. But the counts in
    \cite[Section~4.3]{SW} and~\cite[Appendix~A]{Chor} give
    \[
        |M_J|-1 \ =\ 97 \ >\ 3^4
        \qquad\text{and}\qquad
        \Phi(M_J) \ =\ 448 \ >\ 2^4\,4! \, ,
    \]
    contradicting the fact that $M_J$ is a minimizer.

    Hence $\Gamma$ is a cograph. By~\cite{Seinsche}, it can be obtained
    from single vertices by taking disjoint unions and graph joins.
    Replace each vertex $i$ by $[-e_i,e_i]$, disjoint unions by direct
    sums and graph joins by Cartesian products. This gives a Hanner
    polytope $H$. We claim that $\Gamma(L(H))=\Gamma$. Indeed,
    a section on two coordinates belonging to the same factor is the
    corresponding section of that factor. On one coordinate from each
    factor we get the direct sum of two segments or their product,
    respectively. Thus we obtain no edges between the two vertex sets
    in the first case and all possible edges in the second.

    Since $L(H)$ and $L$ are minimizers with the same graph,
    Proposition~\ref{prop:signed-incidence} gives the desired equivariant
    isomorphism.
\end{proof}

\section{Unconditional lattices from balanced complexes}\label{sec:balanced}

\newcommand{\hDelta}{\hat{\Delta}}
We identify a simplicial complex $\Delta$ with its face poset, which is a meet-semilattice.
Adjoining a new maximum $\Ltop$ yields a lattice which
we denote by $\hDelta = \Delta \cup \{ \Ltop \}$.

The \Def{octahedralization} $O(\Delta)$ is obtained by replacing each
vertex $v$ by two vertices $v^+,v^-$ and each face $F$ by all its signings
\[
    F^\eps \ :=\ \{v^{\eps(v)}:v\in F\} \, , \qquad
    \eps:F\to\{+,-\} \, .
\]
Thus a simplex on $d$ vertices gives the boundary of a $d$-crosspolytope.
Octahedralization is a special case of inflation~\cite[Section~6]{BWW}.

Let $\Delta$ be pure of dimension $d-1$, where $d\ge1$. We call $\Delta$ \Def{balanced} if there is a map $\kappa:V(\Delta)\to[d]$ such that the vertices of each facet have distinct colors; see Stanley~\cite{Stanley-CC}.
For example, if $P$ is a finite bounded graded poset of rank $d+1$, then
its order complex $\Delta(\ov{P})$ is balanced with color given by rank.
We write $\Delta_J$ for the subcomplex induced by the colors in $J$.

We define involutions $s_1,\dots,s_d$ on $L = \hat O(\Delta)$ by letting
$s_i$ interchange $v^+$ and $v^-$ for all vertices $v$ of color $i$.
\begin{prop}\label{prop:balanced}
    For a balanced complex $\Delta$, $L=\hat O(\Delta)$ is
    unconditional of rank $d+1$ with
    \[
        L_I \ = \ \hat O(\Delta_{[d]\setminus I})
        \qquad\text{and}\qquad L/G \ \cong \  \hDelta \, .
    \]
    Conversely, let $\Sigma$ be a simplicial complex such that
    $\hat\Sigma$ is unconditional of rank $d+1$ and every vertex
    orbit has cardinality two. Then $\Sigma$ is equivariantly isomorphic
    to $O(\Delta)$ for some balanced simplicial complex $\Delta$.
\end{prop}
\begin{proof}
    The involutions commute and $s_I$ fixes $F^\eps$ precisely when
    $\kappa(F)\cap I=\emptyset$. This gives~\eqref{eq:product-compatibility}
    and the formula for $L_I$. Every facet of $\Delta_J$ has $|J|$ vertices,
    since any face extends to a facet of $\Delta$ which we can restrict to $J$.
    Hence $L_I$ has the required rank. All signings of a face form a single
    orbit. Taking the all-positive representatives identifies the orbit
    order with inclusion.

    For the converse, set $L=\hat\Sigma$. Since every vertex orbit
    has cardinality two, each vertex $v$ has singleton support, say
    $S(v)=\{i\}$. Give $v$ color $i$. Two distinct vertices of color $i$
    lie in the rank-$2$ sublattice $L_{[d]\setminus\{i\}}$ and hence
    have join $\Ltop$. Thus each face of $\Sigma$ contains at most one
    vertex of each color.

    Choose one vertex from each orbit and call it positive. Let $\Delta$
    be the subcomplex of $\Sigma$ induced by the positive vertices.
    Since $s_i$ interchanges the two vertices in each orbit of color $i$
    and fixes all other vertices, we can change the signs of the vertices
    of any face independently. Thus every facet of $\Delta$ is a facet
    of $\Sigma$ and has all $d$ colors. Moreover, the faces of $\Sigma$
    are precisely the signings of the faces of $\Delta$, giving the
    desired equivariant isomorphism.
\end{proof}

\begin{cor}\label{cor:balanced-properties}
    For $L=\hat O(\Delta) $ as above, all $L_I$ are relatively
    complemented. They are all Cohen--Macaulay over $K$ if and only if
    $\Delta$ is Cohen--Macaulay over $K$.
\end{cor}
\begin{proof}
    For relative complements it suffices to consider intervals $[F,\Ltop]$,
    since all others are Boolean. If $F\prec H\prec\Ltop$, choose a signed
    vertex of $H\setminus F$ and adjoin its opposite to $F$. The resulting
    face meets $H$ in $F$ and joins it to $\Ltop$. This works in every $L_I$.

    A complex and its augmented face lattice are Cohen--Macaulay over the
    same fields, since the open intervals ending at $\Ltop$ give barycentric
    subdivisions of links. By~\cite[Corollary~6.4]{BWW}, inflation preserves
    and reflects Cohen--Macaulayness. Thus $L_I$ is Cohen--Macaulay exactly
    when $\Delta_{[d]\setminus I}$ is. The claim follows from Stanley's
    rank-selection theorem~\cite{StanleyBalanced}.
\end{proof}

For $J\ne\emptyset$ the orbit number $c_J$ of Section~\ref{Sec:face_orbits}
is the flag number $f_J(\Delta)$ counting faces with color set $J$.
Counting signings and ordering the vertices of each signed facet gives
\[
    |L|-1 \ =\ \sum_{F\in\Delta}2^{|F|}
    \qquad\text{and}\qquad
    \Phi(L) \ =\ 2^d d!\, f_{d-1}(\Delta) \, .
\]
Unless $\Delta$ is a simplex, $L$ is not polytopal. Indeed, each facet of
$\Delta$ gives a crosspolytope boundary in $O(\Delta)$. Their fundamental
cycles have disjoint facet supports and hence are linearly independent
in top reduced homology, whereas a sphere has top Betti number one.

\begin{example}[Signed chains]\label{ex:signed-chains}
    Let $P$ be any finite graded poset of rank $d+1$ with minimum and maximum.
    Apply Proposition~\ref{prop:balanced} to the order complex $\Delta(\ov P)$
    with its rank coloring. The proper elements of $L$ are the nonempty
    chains in $\ov P$ with a sign on each element. Thus all $L_I$ are
    Cohen--Macaulay over $K$ if and only if $P$ is Cohen--Macaulay over $K$.
    Moreover, $c_J=f_J(P)$ for $J\ne\emptyset$,
    where $f_J(P)$ counts chains in $\ov P$ with rank set $J$.
    With $f_\emptyset(P)=1$ we get
    \[
        |L|-1=\sum_{J\subseteq[d]}2^{|J|}f_J(P)
        \qquad\text{and}\qquad
        \Phi(L)=2^d d!\,\Phi(P) \, .
    \]

    If $P=\hat\Sigma$ for a simplicial complex $\Sigma$, this applies
    the construction to the barycentric subdivision of $\Sigma$.
    For instance, take the six-vertex triangulation of $\mathbb{R}P^2$.
    Its subdivision has $31$ vertices, $90$ edges and $60$ triangles.
    We obtain a nonpolytopal lattice of rank four with $904$ elements and
    $2880$ full flags. All nonempty faces of the triangulation have spherical links, and
    $\widetilde H_1(\mathbb{R}P^2;K)$ vanishes precisely when
    $\operatorname{char}K\ne 2$. Thus all $L_I$ are Cohen--Macaulay over
    $K$ precisely in characteristic different from two.
\end{example}

\section{Concluding remarks}

In Section~\ref{Sec:face_orbits} we proved the $3^d$-conjecture for
unconditional lattices under the assumption that all fixed lattices
$L_I$ are Cohen--Macaulay.

\begin{question}\label{q:cm-faces}
    Let $L$ be an unconditional lattice of rank $d+1$. If $L$ is
    Cohen--Macaulay over some field, is $|L|\ge 3^d+1$?
\end{question}

Since an orbit with support $J$ has $2^{|J|}$ elements, an affirmative
answer to the following question would imply the bound in
Question~\ref{q:cm-faces}.

\begin{question}\label{q:cm-supports}
    Let $L$ be an unconditional lattice of rank $d+1$ that is
    Cohen--Macaulay over some field. Does every nonempty subset of $[d]$
    occur as the support of an element of $L$?
\end{question}

Both questions have an affirmative answer for $d\le 3$. In fact, singleton
and two-element supports occur in every unconditional lattice. For singletons
this follows from the rank condition. For a cover $x \prec y$ the supports
are comparable by inclusion. Indeed, if $i\in S(x)\setminus S(y)$, then
$y=x\vee s_i x$ and hence $S(y)\subseteq S(x)$. In the coordinate section
$M_{\{i,j\}}$ the supports of the two proper elements of a full flag
are therefore comparable. Since their union is $\{i,j\}$, one of them
equals $\{i,j\}$.

It remains to find an element of full support for $d=3$. The central
involution pairs the nonempty chains in $\ov L$, so the reduced Euler
characteristic of $\Delta(\ov L)$ is odd. By Cohen--Macaulayness there
is a nonzero $2$-cycle. Suppose no element has full support. For every
triangle with cover relations $x\prec y$, $y \prec z$ the three supports cover $[3]$. By
comparability along covers, $S(x)$ and $S(z)$ are distinct pairs and
$S(y)=S(x)\cap S(z)$. Thus $x$ and $z$ determine $y=x\vee s_i x$ for
the unique $i\in S(x)\setminus S(z)$. Every triangle therefore has an
edge contained in no other triangle, a contradiction.

\bibliographystyle{abbrvurl}
\bibliography{UnconditionalLattices}
\end{document}